\documentclass[12pt]{article}
\usepackage[T1]{fontenc}
\usepackage{lmodern}
\usepackage{amsmath,amssymb,amsthm,mathtools,bm}
\usepackage{graphicx,graphics}
\usepackage{booktabs,multirow,threeparttable}
\usepackage{color,float,epstopdf,subfigure,setspace,mathrsfs,enumitem,placeins}
\usepackage{hyperref}
\hypersetup{colorlinks=true,linkcolor=red,anchorcolor=red,citecolor=red,urlcolor=black,
pdftitle={The sharp upper bound on the number of zeros of Abelian integrals for a class of perturbed pendulum equations},
pdfauthor={Xiuli Cen, Shangming Chen, Chunhang Zhang}}

\renewcommand{\arraystretch}{1.5}
\numberwithin{equation}{section}

\newtheorem{theorem}{Theorem}[section]
\newtheorem{knownthm}{Theorem}

\newtheorem{lemma}[theorem]{Lemma}
\newtheorem{proposition}[theorem]{Proposition}
\theoremstyle{definition}
\newtheorem{definition}[theorem]{Definition}
\newcommand{\dd}{\,\mathrm d}

\title{\bfseries The sharp upper bound on the number of zeros of Abelian integrals for a class of perturbed pendulum equations}
\author{\large
Xiuli Cen$^{1}$\thanks{cenxiuli@csu.edu.cn, cenxiuli2010@163.com.}
\quad
Shangming Chen$^{1}$\thanks{Corresponding author. E-mail: shangmingchen\_edu@163.com.}
\quad
Chunhang Zhang$^{1}$\thanks{chunhangzhang2025@163.com.}\\
$^{1}${\small School of Mathematics and Statistics, HNP-LAMA, Central South University,}\\
{\small Changsha, Hunan 410083, China}}
\date{}

\begin{document}
\maketitle

\begin{center}
\begin{minipage}{140mm}
{\bfseries Abstract}\,
In this paper, we investigate the number of zeros of the nonzero Abelian
integrals associated with the perturbed pendulum equation
$\ddot{x}+\sin x=\varepsilon\sum_{s=s_1}^{s_2}Q_{n,s}(x)\dot{x}^{s}$
in the oscillatory region, where $0<|\varepsilon|\ll1$, $s_1$ and $s_2$ are nonnegative integers with $s_1\le s_2$,
and each $Q_{n,s}$ is a trigonometric polynomial of degree at most $n$.
In~\cite{CenLiu}, the authors gave a range for the upper bound on the
number of zeros of these integrals.
If $[s_1,s_2]$ contains at least one odd integer, we show that for
every integer $n\ge1$ the sharp upper bound is
$$
 n+2r+\max\left\{0,\left\lfloor\frac{n-p-1}{2}\right\rfloor\right\},
$$
where $2p+1$ is the smallest of the $r+1$ odd integers in $[s_1,s_2]$.
This bound is attained by an Abelian integral with only simple zeros. We characterize the space of Abelian integrals in terms of Gauss hypergeometric functions and apply the theory of Chebyshev systems to obtain the upper bound. Four explicit examples confirm the predicted zero counts.

\vspace{3mm}

\vspace{3mm}
\end{minipage}
\end{center}

\newpage
\section{Introduction}\label{sec:intro}
\hspace*{\parindent}
The second part of Hilbert's $16$th problem asks for the maximum number and relative configuration of limit cycles of planar polynomial differential systems of degree $n$, where $n\ge2$ \cite{H00}. When $n=1$, linear planar differential systems have no limit cycles. In 1977, Arnol'd proposed a weakened form of this problem for small polynomial perturbations of Hamiltonian systems \cite{A77,A12}. The problem asks for a uniform upper bound on the number of isolated zeros, counted with multiplicity, of the nonzero Abelian integral
$$
I(h)=\oint_{\Gamma_{h}} g(x, y) \mathrm{d} x-f(x, y) \mathrm{d} y,
$$
on an open interval $J$, where $f(x,y)$ and $g(x,y)$ are perturbation polynomials of prescribed degree and $\Gamma_h$ is a compact component of the level set $H(x,y)=h$. Here $H(x,y)$ is a polynomial Hamiltonian of prescribed degree, and $J\subset\mathbb R$ is a maximal open interval on which a continuous family of ovals $\Gamma_h$ exists.

By the Poincar\'e--Pontryagin theorem \cite{P90,P34}, the Abelian integral $I(h)$ is the first-order Melnikov function. If $I(h)\not\equiv0$, the number of its zeros on $J$, counted with multiplicity, gives an upper bound for the number of limit cycles bifurcating from the period annulus. Each simple zero $h_0\in J$ gives rise to a unique hyperbolic limit cycle bifurcating from $\Gamma_{h_0}$. In some cases, $f(x,y)$, $g(x,y)$, and $H(x,y)$ are not polynomials. Following the terminology commonly used in the literature \cite{GrauManosasVilladelprat,LL10}, we nevertheless refer to $I(h)$ as an Abelian integral. In general, it is difficult to study the number of zeros of Abelian integrals associated with nonalgebraic first integrals; see, for example, \cite{CLZ20,GGM2016,L12,LX20}.

Consider the classical perturbed pendulum equation
$$
 \ddot{x}+\sin x=\varepsilon\sum_{s=0}^{m_0}Q_{n,s}(x)\dot{x}^{s},
$$
where $0<|\varepsilon|\ll1$, $m_0$ is a nonnegative integer, and each $Q_{n,s}(x)$ is a real trigonometric polynomial of degree at most $n$. With $y=\dot{x}$, this equation takes the form
$$
 \dot{x}=y,\qquad \dot{y}=-\sin x+\varepsilon\sum_{s=0}^{m_0}Q_{n,s}(x)y^s.
$$
The unperturbed system on the cylinder has Hamiltonian
$$
 H(x,y)=\frac{y^2}{2}+1-\cos x.
$$
In the plane, the equilibria $(k\pi,0)$, $k\in\mathbb Z$, of the unperturbed system are centers for even $k$ and saddles for odd $k$. For $0<h<2$, let $\Gamma_h$ denote the oval of $H(x,y)=h$ that surrounds the origin in the strip $-\pi<x<\pi$, oriented by the Hamiltonian flow. These ovals form the period annulus known as the oscillatory region. For $h>2$, each level set $H(x,y)=h$ consists of two periodic orbits on the cylinder, one in $y>0$ and the other in $y<0$. As $h$ varies over $(2,\infty)$, the two families of orbits fill the upper and lower rotary regions, respectively.

Gasull, Geyer, and Ma\~nosas \cite{GGM2016} obtained upper bounds for the number of zeros of the first-order Melnikov function in both the oscillatory and the rotary regions. Their bound in the oscillatory region depends on $n$ and the largest exponent $m_0$. To obtain sharper bounds for particular families of perturbations, they also considered the system
\begin{equation}\label{eq:system}
 \dot{x}=y,\qquad
 \dot{y}=-\sin x+\varepsilon\sum_{s=s_1}^{s_2}Q_{n,s}(x)y^s,
\end{equation}
where $s_1,s_2$ are integers with $0\le s_1\le s_2$. The first-order Melnikov function of system \eqref{eq:system} in the oscillatory region is
$$
 M(h)=\oint_{\Gamma_h}\sum_{s=s_1}^{s_2}Q_{n,s}(x)y^s\dd x,\qquad 0<h<2.
$$
By symmetry, $M(h)$ vanishes identically if $[s_1,s_2]$ contains no odd integer. Suppose henceforth that this interval contains $r+1$ odd integers, the smallest of which is $2p+1$. Therefore, $M(h)$ can be rewritten as
\begin{equation}\label{eq:melnikov}
 M(h)=\oint_{\Gamma_h}\sum_{s=0}^{r}Q^e_{n,2p+2s+1}(x)y^{2p+2s+1}\dd x,
 \qquad 0<h<2,
\end{equation}
where $Q^e_{n,s}$ denotes the even part of $Q_{n,s}$.

Gasull, Geyer, and Ma\~nosas gave bounds for the number of zeros of the Melnikov function \eqref{eq:melnikov} in \cite[Theorem B(b)]{GGM2016}. However, the stated upper bound does not hold in general. As Cen and Liu \cite{CenLiu} pointed out, the functions $\frac{\cos^j x}{\sin x}$ used in the proof are singular at $x=0$ and hence do not satisfy the analyticity hypothesis of the Chebyshev criterion applied there. Cen and Liu obtained the following corrected result for $n\ge1$ \cite[Theorem~1.3]{CenLiu}.

\begin{knownthm}\label{thm:cen-liu}
Consider the system \eqref{eq:system} and its associated first-order Melnikov function $M(h)$ in \eqref{eq:melnikov}.
\begin{enumerate}[label=\textup{(\roman*)},leftmargin=*,itemsep=2pt]
\item If $M(h)$ is not identically zero and $1\le n\le2$, then it has at most $n+2r$ zeros on $(0,2)$ counting multiplicity and this bound is sharp.
\item If $n\ge3$, then every nonzero $M(h)$ has at most $2n+2r-2$
zeros on $(0,2)$, counted with multiplicity, and there exists a
nonzero $M(h)$ with at least $n+2r$ zeros on $(0,2)$.
\item If $s_1=s_2$ is odd and $s_1\ge2n-1$, or if $s_1=s_2=1$
and $n=2$, then every nonzero $M(h)$ has at most $n$ zeros on
$(0,2)$, counted with multiplicity, and this bound is optimal.
If $s_1=s_2$ is odd, $s_1<2n-1$, and $n\ge3$, then every nonzero
$M(h)$ has at most $2n-2$ zeros on $(0,2)$, counted with
multiplicity, and there exists a nonzero $M(h)$ with at least $n$
zeros on $(0,2)$. For example, when $s_1=s_2=1$ and $n=3$, $M(h)$
can have $4$ zeros on $(0,2)$, and this bound is sharp. When
$s_1=s_2=1$ and $n=4$, $M(h)$ can have $5$ zeros on $(0,2)$.
\end{enumerate}
\end{knownthm}
Limit cycle bifurcations have been studied for a variety of pendulum-type systems \cite{Morozov1989,SandersCushman1986,ShiHanZhang2021,Tian}, including the whirling pendulum \cite{GGM2020,Lichardova1999,Yang2024}. However, for trigonometric perturbations of arbitrary degree with $M(h)\not\equiv0$, few results give a sharp upper bound on the number of limit cycles that can bifurcate from the oscillatory period annulus of the classical pendulum.

For system~\eqref{eq:system}, fix integers $n\ge1$ and $p,r\ge0$. Let $\mathcal{S}_M$ be the real vector space of all functions $M(h)$ of the form \eqref{eq:melnikov}. For nonzero functions in $\mathcal{S}_M$, let $Z_{n,p,r}$ denote the sharp upper bound on the number of zeros on $(0,2)$, counted with multiplicity. Our main theorem determines this bound and shows that it is attained with all zeros simple. We write $\lfloor x\rfloor$ for the greatest integer less than or equal to $x$.

\begin{theorem}\label{thm:main}
Consider system \eqref{eq:system} with $n\ge1$. If $[s_1,s_2]$ contains $r+1$ odd integers and the smallest of them is $2p+1$, then
\begin{equation}\label{eq:main}
 Z_{n,p,r}=n+2r+\max\left\{0,\left\lfloor\frac{n-p-1}{2}\right\rfloor\right\}.
\end{equation}
Moreover, the perturbation polynomials $Q_{n,s}(x)$ can be chosen so that $M(h)$ has exactly $Z_{n,p,r}$ simple zeros on $(0,2)$.
\end{theorem}

To compare Theorems~\ref{thm:cen-liu} and~\ref{thm:main}, write
\begin{equation}\label{eq:counts}
 m=\max\left\{0,\left\lfloor\frac{n-p-1}{2}\right\rfloor\right\}.
\end{equation}
Table~\ref{tab:comparison} summarizes the results of the two theorems. We note that the sharp upper bound can vary with $p$ even when $n$ and $r$ are fixed.

\begin{table}[!htbp]
\centering\small
\setlength{\belowcaptionskip}{5pt}
\caption{Results for $Z_{n,p,r}$.}\label{tab:comparison}
\renewcommand{\arraystretch}{1.18}
\begin{tabular*}{0.96\linewidth}{@{\extracolsep{\fill}}ccc@{}}
\toprule
$n$ & Theorem~\ref{thm:cen-liu} (General bounds) & Theorem~\ref{thm:main} (Exact value)\\
\midrule
$1$ & $2r+1$ & $2r+1$\\
$2$ & $2r+2$ & $2r+2$\\
$3$ & $[2r+3,\,2r+4]$ & $2r+4\ (p=0),\quad 2r+3\ (p\ge1)$\\
$4$ & $[2r+4,\,2r+6]$ & $2r+5\ (p=0,1),\quad 2r+4\ (p\ge2)$\\
$\vdots$ & $\vdots$ & $\vdots$\\
\addlinespace[2pt]
$n$ & $[n+2r,\,2n+2r-2]$ & $n+2r+m$\\[2pt]
\bottomrule
\end{tabular*}
\end{table}

\FloatBarrier

The remainder of the paper is organized as follows. In Section~\ref{sec:prelim}, we express each basic integral appearing in $M(h)$ in terms of a Gauss hypergeometric function, and recall criteria for counting zeros of real analytic functions. In Section~\ref{sec:positive}, we use contiguous relations for Gauss hypergeometric functions to obtain a hypergeometric representation of $\mathcal{S}_M$. We combine this representation with the theory of Chebyshev systems to prove the upper bound in Theorem~\ref{thm:main}. We then construct an Abelian integral that attains this bound with only simple zeros. In Section~\ref{sec:numerical}, we use analytic arguments, exact symbolic computation, and interval arithmetic to prove that four explicit perturbations with rational coefficients attain the sharp upper bound with all zeros simple.

\section{Preliminary results}\label{sec:prelim}
\hspace*{\parindent}

In this section, we present some preliminary results needed for the proofs of our main result.

\subsection{Hypergeometric representations}
\hspace*{\parindent}
Set
\begin{equation}\label{pre:variables}
 z=\frac{h}{2},\qquad \delta=1-z,\qquad u=\frac{1+\cos x}{2}.
\end{equation}
As $h\to0^+$ and $h\to2^-$, the pair $(z,\delta)$ tends to $(0,1)$ and $(1,0)$, respectively. Write $x_h=\arccos(1-h)$, so that $\Gamma_h$ intersects the $x$-axis at $(\pm x_h,0)$. For $0\le x\le x_h$, we have
$$
 \mathrm du=-\frac{\sin x}{2}\,\mathrm dx
           =-\sqrt{u(1-u)}\,\mathrm dx,
 \quad y^2=2(h-1+\cos x)=4(u-\delta).
$$
For each $0\le s\le r$, the trigonometric polynomial $Q^e_{n,2p+2s+1}(x)$ contains only a constant term and cosine terms. Since $\cos(kx)$ is a polynomial of degree $k$ in $\cos x$ and $\cos x=2u-1$, we can write
\begin{equation}\label{pre:poly-coefficients}
 Q^e_{n,2p+2s+1}(x)=\sum_{k=0}^{n}a_{s,k}u^k,\qquad 0\le s\le r.
\end{equation}
Using symmetry to reduce the integral in \eqref{eq:melnikov} to $0\le x\le x_h$ and then making the change of variables \eqref{pre:variables}, we obtain
\begin{equation}\label{pre:layer-sum}
\begin{aligned}
 M(h)
 &=4\sum_{s=0}^{r}\int_0^{x_h}
   Q^e_{n,2p+2s+1}(x)\bigl[2(h-1+\cos x)\bigr]^{p+s+\frac{1}{2}}\,\mathrm dx \\
 &=\sum_{s=0}^{r}\sum_{k=0}^{n}2^{2p+2s+3}a_{s,k}
   \int_\delta^1\frac{(u-\delta)^{p+s+\frac{1}{2}}u^k}{\sqrt{u(1-u)}}\,\mathrm du \\
 &=\sum_{s=0}^{r}\sum_{k=0}^{n}
   2^{2p+2s+3}a_{s,k}\,\mathcal J_{s,k}(\delta),
\end{aligned}
\end{equation}
where
\begin{equation}\label{lo:layers}
 \mathcal J_{s,k}(\delta)
 =\int_\delta^1
   \frac{(u-\delta)^{p+s+\frac{1}{2}}u^k}{\sqrt{u(1-u)}}\,\mathrm du,
 \qquad 0\le s\le r,\quad 0\le k\le n .
\end{equation}
By \eqref{pre:variables}, $h=2z=2(1-\delta)$. We retain the notation $\mathcal{S}_M$ when the independent variable is $z$ or $\delta$, writing its elements as $M(2z)$ or $M\bigl(2(1-\delta)\bigr)$, respectively. Since the coefficients $a_{s,k}$ can be chosen independently, it follows from \eqref{pre:layer-sum} that
$$
 \mathcal{S}_M=\operatorname{span}_{\mathbb R}
 \bigl\{\mathcal J_{s,k}(\delta)\mid 0\le s\le r,\ 0\le k\le n\bigr\}.
$$

For $|z|<1$ and $c\notin\{0,-1,-2,\ldots\}$, the Gauss hypergeometric function is defined by the power series \cite{AbramowitzStegun}
$$
 {}_2F_1(a,b;c;z)=\sum_{j=0}^{\infty}
 \frac{a^{(j)}b^{(j)}}{c^{(j)}\,j!}\,z^j ,
$$
where $z$ is the independent variable, $a$ and $b$ are the numerator parameters, and $c$ is the denominator parameter. The rising factorial $a^{(j)}$ is defined by $a^{(0)}=1$ and $a^{(j)}=a(a+1)\cdots(a+j-1)$ for $j\ge1$.

Let $\mathrm B(a,b)$ and $\Gamma(a)$ denote the beta and gamma functions, respectively.

\begin{lemma}\label{pre:layerforms}
For $0<z<1$, we have
\begin{equation}\label{pre:hyper}
 \mathcal J_{s,k}(1-z)
 =z^{p+s+1}\mathrm B\!\left(\frac{1}{2},p+s+\frac{3}{2}\right)
 {}_2F_1\!\left(\frac{1}{2}-k,\frac{1}{2};p+s+2;z\right).
\end{equation}
\end{lemma}
\begin{proof}
Set $\delta=1-z$ and substitute $u=1-zv$ in \eqref{lo:layers}. Then $u-\delta=z(1-v)$ and $1-u=zv$. A direct calculation gives
\begin{equation}\label{pre:layer-substitution}
 \mathcal J_{s,k}(1-z)
 =z^{p+s+1}\int_0^1 v^{-\frac{1}{2}}(1-v)^{p+s+\frac{1}{2}}
      (1-zv)^{k-\frac{1}{2}}\dd v .
\end{equation}
For $0<z<1$ and $C>B>0$, Euler's integral representation of the Gauss hypergeometric function \cite{AbramowitzStegun} gives
\begin{equation}\label{pre:euler-integral}
 \int_0^1 v^{B-1}(1-v)^{C-B-1}(1-zv)^{-A}\dd v
 =\mathrm B(B,C-B)\,{}_2F_1(A,B;C;z).
\end{equation}
Matching the exponents of $v$, $1-v$, and $1-zv$ in \eqref{pre:layer-substitution} and \eqref{pre:euler-integral}, we find
$$
 B-1=-\frac{1}{2},\qquad C-B-1=p+s+\frac{1}{2},\qquad -A=k-\frac{1}{2}.
$$
Hence $A=\frac{1}{2}-k$, $B=\frac{1}{2}$, and $C=p+s+2$. These values satisfy $C>B>0$, so \eqref{pre:hyper} follows from \eqref{pre:euler-integral}.

This completes the proof.
\end{proof}

\subsection{Counting zeros of real analytic functions}\label{pre:ect}
\hspace*{\parindent}
Let $g_0(x),\ldots,g_d(x)$ be real analytic functions on an open interval $I$.
We say that the ordered family $\{g_0,\ldots,g_d\}$ is an \emph{extended complete Chebyshev system} (ECT-system) on $I$ if, for every $j=0,\ldots,d$, each nontrivial linear combination
$$
 c_0g_0(x)+\cdots+c_jg_j(x)
$$
has at most $j$ zeros on $I$, counted with multiplicity \cite{KarlinStudden,Mardesic}.

\begin{definition}[\cite{GrauManosasVilladelprat}]
For each $j=0,\ldots,d$, the Wronskian of the ordered family $\{g_0,\ldots,g_j\}$ at $x\in I$ is defined by
$$
 \mathbf{W}[g_0,\ldots,g_j](x)
 =
 \begin{vmatrix}
  g_0(x)       & \cdots & g_j(x)       \\
  g_0'(x)      & \cdots & g_j'(x)      \\
  \vdots       &        & \vdots       \\
  g_0^{(j)}(x) & \cdots & g_j^{(j)}(x)
 \end{vmatrix}.
$$
\end{definition}
\begin{lemma}[{\cite{GrauManosasVilladelprat}}]
\label{pre:ectlemma}
The ordered family $\{g_0,\ldots,g_d\}$ is an ECT-system on $I$ if and only if,
for every $j=0,\ldots,d$,
\begin{equation}\label{pre:wronskian}
 \mathbf{W}[g_0,\ldots,g_j](x)\ne0,
 \qquad x\in I.
\end{equation}
\end{lemma}

The following lemma is a version of Rolle's theorem in which zeros are counted with multiplicity.

\begin{lemma}\label{pre:weightedrolle}
Let $f(x)$ and $w(x)$ be real analytic functions on an open interval $I$. Assume that $w(x)>0$ on $I$ and that $w(x)f(x)$ is nonconstant.
If $f(x)$ has at least $k$ zeros on $I$, with $k\in\mathbb{Z}^{+}$,
then $(wf)'(x)$ has at least $k-1$ zeros on $I$,
all zeros being counted with multiplicity.
\end{lemma}

\begin{proof}
Since $w(x)>0$, the zeros of $w(x)f(x)$ on $I$ coincide with those of $f(x)$ and have the same multiplicities.
Choose $q$ distinct zeros of $f(x)$ whose multiplicities sum to at least $k$. The derivative $(wf)'(x)$ has at least $k-q$ zeros at these points, counted with multiplicity. By Rolle's theorem, it also has a zero between each pair of consecutive points. Hence $(wf)'(x)$ has at least $(k-q)+(q-1)=k-1$ zeros on $I$.

This completes the proof.
\end{proof}

\section{Proof of Theorem~\ref{thm:main}}\label{sec:positive}
\hspace*{\parindent}
Throughout this section, fix $n\in\mathbb{Z}^{+}$ and $p,r\in\mathbb{Z}_{\ge0}$, and write
$$
d=n+2r,\qquad
m=\max\left\{0,\left\lfloor\frac{n-p-1}{2}\right\rfloor\right\}.
$$
In Section~\ref{sec:representation}, we use contiguous relations for Gauss hypergeometric functions to obtain a hypergeometric representation of $\mathcal{S}_M$. In Section~\ref{sec:upper}, differentiation formulas for the hypergeometric function, Rolle's theorem and a Wronskian criterion show that every nontrivial $M(h)$ has at most $n+2r+m$ zeros on $(0,2)$, counted with multiplicity. In Section~\ref{sec:attainment}, we construct an integral that attains this bound. We choose a basis of $\mathcal{S}_M$ and use Van Vleck's formula~\cite{VanVleck1902} to show that one of its elements has exactly $m$ simple zeros on $(0,2)$. For every sufficiently small $\eta>0$, we perturb this basis function so that the resulting integral has a zero near each of the original $m$ zeros and at least $n+2r$ additional distinct sign-changing zeros on $(2-\eta,2)$. The upper bound in Section~\ref{sec:upper} and the construction in Section~\ref{sec:attainment} together complete the proof of Theorem~\ref{thm:main}.

\subsection{Hypergeometric representation of \texorpdfstring{$\mathcal{S}_M$}{the space S\_M}}\label{sec:representation}
\hspace*{\parindent}
Recall from \eqref{pre:variables} that $z=\frac{h}{2}$ and $\delta=1-z$. Let $\Theta=z\frac{\mathrm d}{\mathrm dz}$. Given a real polynomial $P(X)=\sum_k p_k X^k$, we write $P(\Theta)=\sum_k p_k\Theta^k$. For $d\in\mathbb{Z}_{\ge0}$, $c\in\mathbb{Z}^{+}$ and $a,b\in\frac{1}{2}+\mathbb{Z}$, set
\begin{equation}\label{up:space}
 \mathcal F_d(a,b;c;z)=\{(P(\Theta)f)(z): \deg P\le d\},
 \quad f(z)={}_2F_1(a,b;c;z).
\end{equation}
 Thus $\mathcal F_d(a,b;c;z)$ is the real linear span of $f,\Theta f,\ldots,\Theta^d f$. For each $i\in\mathbb{Z}_{\ge0}$, the definition of $\Theta$ gives
$$
 \Theta(z^i)=iz^i,\qquad
 \Theta^k(z^i)=i^kz^i,\quad k\ge1.
 $$
Since $\Theta^0$ is the identity operator, $P(\Theta)(z^i)=P(i)z^i$ for every polynomial $P(X)$. Hence
\begin{equation}\label{up:series-weights}
 (P(\Theta)f)(z)=\sum_{i=0}^{\infty}\frac{a^{(i)}b^{(i)}}{c^{(i)}\,i!}\,P(i)z^i.
\end{equation}
Since $a,b\in\frac{1}{2}+\mathbb{Z}$, we have $a^{(i)}b^{(i)}\ne0$ for every $i\ge0$. If $P(\Theta)f\equiv0$, then $P(i)=0$ for all $i\ge0$, so $P=0$. It follows that $\dim\mathcal F_d=d+1$.

To simplify the application of the differentiation formulas in Section~\ref{sec:upper}, we use another basis of $\mathcal F_d(a,b;c;z)$, given by
\begin{equation}\label{up:shiftbasis}
 F_k(z)={}_2F_1(a+k,b;c;z),\qquad 0\le k\le d,
\end{equation}
where $F_0(z)=f(z)={}_2F_1(a,b;c;z)$ is the generator in \eqref{up:space}.
The first-order differentiation formula~\cite{AbramowitzStegun}, with first numerator parameter $a+k$, gives
\begin{equation}\label{up:shift-step}
 (\Theta F_k)(z)=(a+k)\bigl(F_{k+1}(z)-F_k(z)\bigr),\qquad 0\le k\le d-1.
\end{equation}
Thus, for $0\le j\le d$, $(\Theta^j f)(z)$ is a linear combination of $F_0(z),\ldots,F_j(z)$ in which the coefficient of $F_j(z)$ is $a^{(j)}$. These coefficients are nonzero because $a\in\frac{1}{2}+\mathbb{Z}$. Solving successively for $F_0(z),\ldots,F_d(z)$ shows that \eqref{up:shiftbasis} is a basis.

To characterize $\mathcal{S}_M$ in terms of $\mathcal F_d(a,b;c;z)$, we first establish the following lemma.

\begin{lemma}\label{up:direct-shifts}
For any $a,b\in\frac{1}{2}+\mathbb{Z}$, $c\in\mathbb{Z}^{+}$ and $d\in\mathbb{Z}_{\ge0}$, we have
\begin{equation}\label{up:shift-z}
 z\mathcal F_d(a+1,b+1;c+1;z)=\Theta\mathcal F_d(a,b;c;z)
\end{equation}
and
\begin{equation}\label{up:shift-delta}
 (1-z)\mathcal F_d(a+1,b+1;c;z)\subseteq\mathcal F_{d+1}(a,b;c;z).
\end{equation}
\end{lemma}
\begin{proof}
The differentiation formula for the hypergeometric function~\cite{AbramowitzStegun} gives
\begin{equation}\label{up:shift-z-id}
 z\,{}_2F_1(a+1,b+1;c+1;z)=\frac{c}{ab}\Theta\,{}_2F_1(a,b;c;z).
\end{equation}
Moreover, comparing the coefficients of $z^i$ and using the identity
$$
 (a+i)(b+i)-i(c+i-1)=ab+(a+b+1-c)i,
$$
we obtain
\begin{equation}\label{up:shift-delta-id}
 (1-z){}_2F_1(a+1,b+1;c;z)
 ={}_2F_1(a,b;c;z)+\frac{a+b+1-c}{ab}\Theta\,{}_2F_1(a,b;c;z).
\end{equation}
For $0\le k\le d$, replace $a$ by $a+k$ in \eqref{up:shift-z-id}. Since $(a+k)b\ne0$, the resulting identities and the basis in \eqref{up:shiftbasis} give \eqref{up:shift-z}. Similarly, replacing $a$ by $a+k$ in \eqref{up:shift-delta-id} and noting that $F_k(z),\Theta F_k(z)\in\mathcal F_{d+1}(a,b;c;z)$, we obtain \eqref{up:shift-delta}.

This completes the proof.
\end{proof}

We now take
\begin{equation}\label{up:parameters}
 a=\frac{1}{2}-r,\quad b=\frac{1}{2}-n-r,\quad c=p+2,\quad d=n+2r.
\end{equation}

\begin{proposition}\label{up:identification}
The functions $M(2z)$ with $M\in\mathcal{S}_M$ are in one-to-one correspondence with the functions $g(z)$ in $\mathcal F_{n+2r}(a,b;c;z)$ through the relation
\begin{equation}\label{up:representation}
 M(2z)=z^{p+1}g(z),\qquad 0<z<1.
\end{equation}
\end{proposition}
\begin{proof}
Fix $n\ge1$. For any $p,r\in\mathbb{Z}_{\ge0}$, let
$$
 \mathcal{V}_{p,r}=\left\{\frac{M(2z)}{z^{p+1}}\,\middle|\,M\in\mathcal{S}_M\right\}.
$$
It follows from \eqref{pre:layer-sum} and Lemma~\ref{pre:layerforms} that
\begin{equation}\label{Vp}
 \mathcal{V}_{p,r}=\operatorname{span}_{\mathbb R}
 \left\{z^s{}_2F_1\!\left(\frac{1}{2}-k,\frac{1}{2};p+s+2;z\right)
 \,\middle|\,0\le s\le r,\ 0\le k\le n\right\}.
\end{equation}
We prove by induction on $r$ that $\mathcal{V}_{p,r}=\mathcal F_d(a,b;c;z)$ for every $p\ge0$, where $a,b,c,d$ are given by \eqref{up:parameters}.

First suppose that $r=0$. Then $a=\frac{1}{2}$, $b=\frac{1}{2}-n$, $c=p+2$ and $d=n$. Setting $r=0$ in \eqref{Vp} and using $\frac{1}{2}-k=b+n-k$, we obtain
$$
 \begin{aligned}
 \mathcal{V}_{p,0}
 &=\operatorname{span}_{\mathbb R}
   \Bigl\{{}_2F_1\!\bigl({\textstyle\frac{1}{2}}-k,{\textstyle\frac{1}{2}};p+2;z\bigr)
   \Bigm| 0\le k\le n\Bigr\}\\
 &=\operatorname{span}_{\mathbb R}
   \Bigl\{{}_2F_1\!\bigl(b+n-k,a;p+2;z\bigr)
   \Bigm| 0\le k\le n\Bigr\}\\
 &=\operatorname{span}_{\mathbb R}
   \Bigl\{{}_2F_1\!\bigl(b+k,a;c;z\bigr)
   \Bigm| 0\le k\le n\Bigr\}\\
 &=\mathcal F_d(b,a;c;z)\\
 &=\mathcal F_d(a,b;c;z).
 \end{aligned}
$$

Now let $r\ge1$ and assume that the assertion holds for $r-1$ and every $p\ge0$, that is,
\begin{equation}\label{tty}
 \mathcal{V}_{p,r-1}=\mathcal F_{d-2}(a+1,b+1;c;z).
\end{equation}
Next we show that $\mathcal{V}_{p,r}=\mathcal F_d(a,b;c;z)$. The family of functions
$$
z^s{}_2F_1\left(
\frac{1}{2}-k,\frac{1}{2};p+s+2;z
\right),
\qquad 1\le s\le r,
$$
can be reindexed as
$$
z\cdot z^s{}_2F_1\left(
\frac{1}{2}-k,\frac{1}{2};(p+1)+s+2;z
\right), \qquad 0\le s\le r-1.
$$
This, together with \eqref{up:shift-z} and \eqref{tty}, gives
$$
 \begin{aligned}
 \mathcal{V}_{p,r}
 &=\mathcal{V}_{p,0}+z\mathcal{V}_{p+1,r-1}\\
 &=\mathcal{V}_{p,0}+z\mathcal F_{d-2}(a+1,b+1;c+1;z)\\
 &=\mathcal{V}_{p,0}+\Theta\mathcal F_{d-2}(a,b;c;z)\\
 &=\mathcal{V}_{p,0}+\operatorname{span}_{\mathbb R}\{\Theta f,\ldots,\Theta^{d-1}f\}.
 \end{aligned}
$$
It remains to consider $\mathcal{V}_{p,0}$. By \eqref{up:parameters}, for $0\le k\le n$ we have
$$
 {}_2F_1\!\left(\frac{1}{2}-k,\frac{1}{2};c;z\right)
 ={}_2F_1(b+n+r-k,a+r;c;z).
$$
Equation~\eqref{up:shift-step} gives
$$
 F_{j+1}(z)
 =F_j(z)+\frac{1}{a+j}(\Theta F_j)(z)
 =\left(1+\frac{1}{a+j}\Theta\right)F_j(z),
 \qquad 0\le j\le d-1.
$$
By this identity and the symmetry of the hypergeometric function in its two numerator parameters, increasing either numerator parameter $\alpha_*$ by one amounts to applying the operator $1+\frac{1}{\alpha_*}\Theta$. To carry out the shifts
$$
 f(z)={}_2F_1\!\left(b,a;c;z\right)\longmapsto {}_2F_1(b+n+r-k,a+r;c;z),
$$
we apply $(n+r-k)+r=d-k$ such operators in succession. Thus ${}_2F_1(b+n+r-k,a+r;c;z)$ is a linear combination of $f,\Theta f,\ldots,\Theta^{d-k}f$ in which the coefficient of $f$ is $1$ and that of $\Theta^{d-k}f$ is nonzero. Hence $\mathcal{V}_{p,r}\subseteq\mathcal F_d(a,b;c;z)$.

Since $n\ge1$, we may take $k=1$ and $k=0$ to obtain
$$
 \Theta f,\ldots,\Theta^{d-1}f,\quad
 {}_2F_1\!\left(-\frac{1}{2},\frac{1}{2};c;z\right),\quad
 {}_2F_1\!\left(\frac{1}{2},\frac{1}{2};c;z\right)\in\mathcal{V}_{p,r}.
$$
Moreover, ${}_2F_1\!\left(-\frac{1}{2},\frac{1}{2};c;z\right)$ is a linear combination of $f,\Theta f,\ldots,\Theta^{d-1}f$, and ${}_2F_1\!\left(\frac{1}{2},\frac{1}{2};c;z\right)$ is a linear combination of $f,\Theta f,\ldots,\Theta^{d}f$. It follows from the coefficients found above that $\dim\mathcal{V}_{p,r}\ge d+1$. Combining these observations, we obtain
$$
 d+1\le\dim\mathcal{V}_{p,r}\le\dim\mathcal F_d(a,b;c;z)=d+1.
$$
It follows by induction that $\mathcal{V}_{p,r}=\mathcal F_d(a,b;c;z)$
for all $p,r\in\mathbb{Z}_{\ge0}$. Since $z^{p+1}>0$ on $(0,1)$,
the map $M\mapsto g$ defined by \eqref{up:representation} is a
bijection from $\mathcal{S}_M$ onto $\mathcal F_d(a,b;c;z)$.

This completes the proof.
\end{proof}

\subsection{An upper bound for the number of zeros}\label{sec:upper}
\hspace*{\parindent}
By Proposition~\ref{up:identification}, $M(2z)=z^{p+1}g(z)$ with $g(z)$ in the space $\mathcal F_{n+2r}(a,b;c;z)$ defined by \eqref{up:space}. Thus it suffices to show that every nonzero $g(z)$ has at most $n+2r+m$ zeros on $(0,1)$, counted with multiplicity. Throughout this subsection, $\hat{Z}(g)$ denotes the number of zeros of a nonzero function $g$ on $(0,1)$, counted with multiplicity.

By the definition of $m$ in \eqref{eq:counts} and the relations $a-b=n$ and $c=p+2$ in \eqref{up:parameters}, we have
$$
 \begin{aligned}
  m=0   &\iff n\le p+2 \iff |a-b|\le c,\\
  m\ge1 &\iff n>p+2    \iff |a-b|>c,
 \end{aligned}
$$
where $a,b\in\frac{1}{2}+\mathbb{Z}$ and $c\in\mathbb{Z}^{+}$. When $m=0$, the desired bound is $n+2r$. When $m\ge1$, we apply $m$ successive differentiations so that the resulting parameters satisfy $|a-(b+m)|\le c+m$. Rolle's theorem then gives the bound $n+2r+m$ for the original function.

\begin{lemma}\label{up:ect}
Let $d\in\mathbb{Z}_{\ge0}$, $a,b\in\frac{1}{2}+\mathbb{Z}$,
and $c\in\mathbb{Z}^{+}$. If $|a-b|\le c$, then every nonzero
$g(z)\in\mathcal F_d(a,b;c;z)$ satisfies $\hat{Z}(g)\le d$.
\end{lemma}

\begin{proof}
By symmetry of the hypergeometric series in its numerator parameters, we may assume that $a\ge b$, so that $0\le a-b\le c$. We first reduce all parameters satisfying this condition to one of two cases, $a=b$ or $a=b+1$ with $c=1$. Consider the shift
\begin{equation}\label{change}
 (a,b;c)\longmapsto (a-1,b;c-1).
\end{equation}
If $a>b$ and $c>1$, then $0\le(a-1)-b\le c-1$. The shift takes the basis functions $F_k(z)={}_2F_1(a+k,b;c;z)$ in \eqref{up:shiftbasis} to the basis functions ${}_2F_1(a-1+k,b;c-1;z)$ of the new space, where $0\le k\le d$.

To carry out this shift, multiply each basis function by $z^{c-1}(1-z)^{b+1-c}$ and differentiate. For $0\le k\le d$, the first-order formula~\cite{AbramowitzStegun} with first numerator parameter $a+k$ gives
$$
 \frac{\mathrm d}{\mathrm dz}
 \left[z^{c-1}(1-z)^{b+1-c}{}_2F_1(a+k,b;c;z)\right]
 =(c-1)z^{c-2}(1-z)^{b-c}{}_2F_1(a-1+k,b;c-1;z).
$$
For any nontrivial $g(z)\in\mathcal F_d(a,b;c;z)$, set $g_0=g$ and let $g_i(z)$ denote the function obtained after $i$ applications of \eqref{change}. Applying the formula above term by term to the expansion of $g_0$ in the basis~\eqref{up:shiftbasis} gives
$$
 \frac{\mathrm d}{\mathrm dz}\left[z^{c-1}(1-z)^{b+1-c}g_0(z)\right]
 =(c-1)z^{c-2}(1-z)^{b-c}g_1(z),
$$
where $g_1(z)$ has the same coefficients as $g_0(z)$ in the respective bases. Hence $g_1(z)$ is a nontrivial function in $\mathcal F_d(a-1,b;c-1;z)$.

Since $c>1$ and $g_0(z)$ is analytic at $0$, the product $z^{c-1}(1-z)^{b+1-c}g_0(z)$ also vanishes at $z=0$. Including this endpoint zero in the argument of Lemma~\ref{pre:weightedrolle}, we find that the derivative of the product has at least as many zeros on $(0,1)$ as $g_0(z)$, counted with multiplicity. Since $(c-1)z^{c-2}(1-z)^{b-c}>0$ there, we have
\begin{equation}\label{t1t}
 \hat{Z}(g_0)\le\hat{Z}(g_1).
\end{equation}
Repeat \eqref{change} until either the two numerator parameters coincide or the denominator parameter equals $1$. After $\ell$ steps, repeated application of \eqref{t1t} gives
\begin{equation}\label{up:zero-chain}
 \hat{Z}(g_0)\le \hat{Z}(g_1)\le\cdots\le \hat{Z}(g_\ell).
\end{equation}
Hence $\hat{Z}(g_\ell)\le d$ implies $\hat{Z}(g_0)\le d$. Since $a-b\in\mathbb{Z}$, the two possible outcomes are
$$
 \begin{aligned}
&\textbf{Case 1.}\quad 0\le a-b<c,\qquad (a,b;c)\xrightarrow{\,a-b\text{ steps}\,}(b,b;c-a+b),\\
&\textbf{Case 2.}\quad a-b=c,\qquad (a,b;c)\xrightarrow{\,c-1\text{ steps}\,}(b+1,b;1).
 \end{aligned}
$$

As in \eqref{up:space}, let $f(z)={}_2F_1(a,b;c;z)$, where $a,b,c$ now denote the parameters at the last step. In both cases, the Wronskian criterion in Lemma~\ref{pre:ectlemma} reduces the proof to showing that the Wronskian of $f,\Theta f,\ldots,\Theta^{j-1}f$ is nonzero throughout $(0,1)$ for every $j=1,\ldots,d+1$. If this Wronskian vanished at some $z_0\in(0,1)$, its columns would be linearly dependent. There would then exist a nonzero polynomial $P(X)$ of degree at most $j-1$ such that $g(z)=(P(\Theta)f)(z)$ satisfies
$$
 g^{(s)}(z_0)=0,\qquad s=0,\ldots,j-1.
$$
Thus $z_0$ would be a zero of $g(z)$ of multiplicity at least $j$. Each application of $\Theta=z\frac{\mathrm d}{\mathrm dz}$ reduces this multiplicity by at most one. Hence $(\hat{P}(\Theta)g)(z_0)=0$ for every polynomial $\hat{P}(X)$ of degree at most $j-1$. Using $g=P(\Theta)f$ and evaluating \eqref{up:series-weights} at $z=z_0$, we obtain
\begin{equation}\label{maod}
 (\hat P(\Theta)g)(z_0)=\sum_{i=0}^\infty \frac{a^{(i)}b^{(i)}}{c^{(i)}\,i!}\,z_0^iP(i)\hat{P}(i)=0,\qquad \deg \hat{P}\le j-1.
\end{equation}
We choose $\hat{P}(X)$ in each case to derive a contradiction.

\smallskip\noindent\textbf{Case 1.} $a=b$.

Taking $\hat{P}=P$ in \eqref{maod}, as $\deg P\le j-1$, gives
$$
 \sum_{i=0}^\infty \frac{\bigl(b^{(i)}\bigr)^2}{c^{(i)}\,i!}\,z_0^iP(i)^2=0.
$$
This is impossible because $0<z_0<1$, the weights $\frac{\bigl(b^{(i)}\bigr)^2}{c^{(i)}\,i!}$ are positive and $P(X)$ is a nonzero polynomial.

\smallskip\noindent\textbf{Case 2.} $a=b+1$ and $c=1$.

Here $c^{(i)}=1^{(i)}=i!$. Take
$$
 \hat{P}(X)=P(X)+\frac{X}{b}\bigl(P(X)-P(X-1)\bigr).
$$
The leading terms cancel in $P(X)-P(X-1)$, so $\deg\hat{P}\le\deg P\le j-1$. Using $(b+1)^{(i)}=\frac{b+i}{b}b^{(i)}$, we obtain, for $i\ge1$,
$$
 \frac{(b+1)^{(i)}P(i)}{i!}-\frac{b^{(i)}\hat{P}(i)}{i!}
 =\frac{(b+1)^{(i-1)}P(i-1)}{(i-1)!}.
$$
For $i=0$, we have $P(0)-\hat{P}(0)=0$. It follows that
\begin{equation}\label{1p1}
\begin{aligned}
 \sum_{i=0}^{\infty}z_0^i
 \left(\frac{(b+1)^{(i)}P(i)}{i!}-\frac{b^{(i)}\hat{P}(i)}{i!}\right)^2
 &=\sum_{i=1}^{\infty}z_0^i
 \left(\frac{(b+1)^{(i-1)}P(i-1)}{(i-1)!}\right)^2\\
 &=z_0\sum_{i=0}^{\infty}z_0^i\left(\frac{(b+1)^{(i)}P(i)}{i!}\right)^2.
\end{aligned}
\end{equation}
Setting $a=b+1$ and $c=1$ in \eqref{maod}, expanding the square of the difference and using \eqref{1p1}, we obtain
\begin{align*}
 0&=2\sum_{i=0}^{\infty}\frac{(b+1)^{(i)}b^{(i)}}{(i!)^2}\,z_0^i P(i)\hat{P}(i)\\
  &=\sum_{i=0}^{\infty}z_0^i\left[
       \left(\frac{(b+1)^{(i)}P(i)}{i!}\right)^2
       +\left(\frac{b^{(i)}\hat{P}(i)}{i!}\right)^2\right]
       -\sum_{i=0}^{\infty}z_0^i
       \left(\frac{(b+1)^{(i)}P(i)}{i!}-\frac{b^{(i)}\hat{P}(i)}{i!}\right)^2\displaybreak[0]\\
       &=\sum_{i=0}^{\infty}z_0^i\left[
       \left(\frac{(b+1)^{(i)}P(i)}{i!}\right)^2
       +\left(\frac{b^{(i)}\hat{P}(i)}{i!}\right)^2\right]
       -z_0\sum_{i=0}^{\infty}z_0^i\left(\frac{(b+1)^{(i)}P(i)}{i!}\right)^2\\
  &=\sum_{i=0}^{\infty}z_0^i\left[
       (1-z_0)\left(\frac{(b+1)^{(i)}P(i)}{i!}\right)^2
       +\left(\frac{b^{(i)}\hat{P}(i)}{i!}\right)^2\right].
\end{align*}
Since $0<z_0<1$, all these series converge absolutely by the ratio test. Every term on the right is nonnegative. Since $P$ is a nonzero polynomial, $P(i)\ne0$ for some integer $i\ge0$. For this $i$, the first square is positive because $(b+1)^{(i)}\ne0$, so the sum cannot vanish.

Thus, in either case, the vanishing of the Wronskian at $z_0$ would imply \eqref{maod} for every polynomial $\hat{P}(X)$ of degree at most $j-1$, whereas the chosen $\hat{P}(X)$ makes the sum strictly positive. Consequently, for every $j=1,\ldots,d+1$, the Wronskian of the first $j$ basis functions is nonzero throughout $(0,1)$. By Lemma~\ref{pre:ectlemma}, $f,\Theta f,\ldots,\Theta^d f$ form an ECT-system on $(0,1)$. Every nonzero linear combination therefore has at most $d$ zeros there, counted with multiplicity. In particular, $\hat{Z}(g_\ell)\le d$. It follows from \eqref{up:zero-chain} that $\hat{Z}(g)=\hat{Z}(g_0)\le\hat{Z}(g_\ell)\le d$.

This completes the proof.
\end{proof}

For the parameters in \eqref{up:parameters}, we have $|a-b|\le c$
when $m=0$. Taking $d=n+2r$ in Lemma~\ref{up:ect} then gives
$\hat{Z}(g)\le n+2r$.

\begin{lemma}\label{up:positive-m}
If $m\ge1$, equivalently $n>p+2$, then every nonzero $g(z)\in\mathcal F_{n+2r}(a,b;c;z)$ satisfies $\hat{Z}(g)\le n+2r+m$.
\end{lemma}
\begin{proof}
Recall from \eqref{up:parameters} that $d=n+2r$, $a-b=n$ and $c=p+2$, so that $a-b>c$. To make the difference between the numerator parameters at most the denominator parameter, consider the shift
$$
 (a,b;c)\longmapsto(a,b+1;c+1).
$$
It takes the basis functions $F_k(z)={}_2F_1(a+k,b;c;z)$ in \eqref{up:shiftbasis} to ${}_2F_1(a+k,b+1;c+1;z)$ for $0\le k\le d$.

To carry out this shift, multiply each basis function by $(1-z)^b$ and differentiate. Taking $b$ and $a+k$ as the first and second numerator parameters in the first-order formula~\cite{AbramowitzStegun} gives
\begin{equation}\label{up:shift-derivative}
 -\frac{\mathrm d}{\mathrm dz}\left[(1-z)^b F_k(z)\right]
 =(1-z)^{b-1}\frac{b(c-a-k)}{c}\,{}_2F_1(a+k,b+1;c+1;z).
\end{equation}
For any nontrivial $g(z)\in\mathcal F_d(a,b;c;z)$, set $g_0=g$ and let $g_i(z)\in\mathcal F_d(a,b+i;c+i;z)$ denote the function obtained after $i$ steps. As in the proof of Lemma~\ref{up:ect}, we apply \eqref{up:shift-derivative} term by term to the basis expansion of $g_0$ to obtain
$$
 -\frac{\mathrm d}{\mathrm dz}\left[(1-z)^b g_0(z)\right]
 =(1-z)^{b-1}g_1(z).
$$
Since $b,c-a-k\in\frac{1}{2}+\mathbb{Z}$, each factor $\frac{b(c-a-k)}{c}$ is nonzero, so $g_1(z)$ is also nontrivial.

In the proof of Lemma~\ref{up:ect}, the factor $z^{c-1}$ provided a zero at $z=0$. Here the product has value $g(0)$ at that endpoint, and this value can be nonzero, as $F_0(0)=1$. Since both $(1-z)^b$ and $(1-z)^{b-1}$ are positive on $(0,1)$, Lemma~\ref{pre:weightedrolle} gives
$$
 \hat{Z}(g_0)\le 1+\hat{Z}(g_1).
$$
At step $i+1$, formula~\eqref{up:shift-derivative} multiplies the coefficient of the $k$th basis function by
$$
 \frac{(b+i)(c+i-a-k)}{c+i},\qquad 0\le k\le d.
$$
These factors are nonzero because $b+i,c+i-a-k\in\frac{1}{2}+\mathbb{Z}$ and $c+i\in\mathbb{Z}^{+}$. Thus each $g_i$ has a nonzero coefficient in its basis expansion. Iterating the preceding estimate gives
$$
 \hat{Z}(g_0)\le 1+\hat{Z}(g_1)\le\cdots\le \ell+\hat{Z}(g_\ell).
$$

Each step reduces the difference between the numerator parameters by one. Since $a-b=n$, the parameters coincide after $n$ steps, so it suffices to consider $0\le\ell\le n$. After $\ell$ steps, their difference is $n-\ell$ and the denominator parameter is $c+\ell=p+2+\ell$. The number of steps required is therefore the least nonnegative integer $\ell$ such that $n-\ell\le c+\ell$, namely,
$$
\ell_{\min}= \left\lceil\frac{n-p-2}{2}\right\rceil
 =\left\lfloor\frac{n-p-1}{2}\right\rfloor=m,
$$
where $\lceil x\rceil$ denotes the least integer greater than or equal to $x$. The resulting parameters satisfy $a,b+m\in\frac{1}{2}+\mathbb{Z}$,
$c+m\in\mathbb{Z}^{+}$ and $0\le a-(b+m)=n-m\le c+m$.

Applying Lemma~\ref{up:ect} to
$g_m\in\mathcal F_d(a,b+m;c+m;z)$ gives $\hat{Z}(g_m)\le d$.
Taking $\ell=m$ in the iterated inequality yields
$$
 \hat Z(g)\le m+\hat Z(g_m)\le d+m=n+2r+m.
$$

This completes the proof.
\end{proof}

Lemmas~\ref{up:ect} and~\ref{up:positive-m} give $\hat{Z}(g)\le n+2r+m$ in both cases. Since $M(2z)=z^{p+1}g(z)$ and $z^{p+1}>0$ for $0<z<1$, every nonzero $M(h)\in\mathcal{S}_M$ has at most $n+2r+m$ zeros on $(0,2)$, counted with multiplicity. Consequently,
\begin{equation}\label{up:bound}
 Z_{n,p,r}\le n+2r+m.
\end{equation}

\subsection{Sharpness of the upper bound}\label{sec:attainment}
\hspace*{\parindent}
Now we show that the upper bound \eqref{up:bound} is attained. Recall that $d=n+2r$. We first construct a basis of $\mathcal{S}_M$ using Lemma~\ref{up:direct-shifts}. As in \eqref{pre:variables}, write $z=\frac{h}{2}$ and $\delta=1-z$. With $a,b,c$ as in \eqref{up:parameters}, set
\begin{equation}\label{lo:gamma-shifts}
 \tilde{A}=c-a=p+r+\frac{3}{2},\qquad \tilde{B}=c-b=p+n+r+\frac{3}{2}=\tilde{A}+n.
\end{equation}
For $0\le j\le d$, set $\ell=d-j$ and let $u_j$ be any nonnegative integer. By symmetry, we may interchange the two numerator parameters of the hypergeometric function. Applying \eqref{up:shift-delta} $u_j$ times and then \eqref{up:shift-z} $\ell$ times, we obtain
\begin{equation}\label{lo:basis-inclusion}
 z^\ell\delta^{u_j}{}_2F_1(b+\ell+u_j,a+\ell+u_j;c+\ell;z)
\in z^\ell\mathcal F_{u_j}(a+\ell,b+\ell;c+\ell;z)
 \subseteq\mathcal F_{\ell+u_j}(a,b;c;z).
\end{equation}
By \eqref{lo:basis-inclusion}, the above function belongs to
$\mathcal F_d(a,b;c;z)$ provided that $\ell+u_j\le d$,
i.e., $u_j\le j$. Since $c-a-b=p+1+d$, we have
$$
(c+\ell)-(b+\ell+u_j)-(a+\ell+u_j)=p+1+j-2u_j.
$$
To ensure that the hypergeometric function has a finite limit
or a logarithmic singularity at $z=1$, we further require
$p+1+j-2u_j\ge0$. We choose $u_j$ to be the largest integer
satisfying both conditions. More precisely, we set
$$
u_j=\min\left\{j,\left\lfloor\frac{p+1+j}{2}\right\rfloor\right\},
\qquad v_j=p+1+j-u_j.
$$
It follows directly from the definitions that $u_j\le v_j$
and $(u_0,v_0)=(0,p+1)$. Moreover, for $0\le j<d$,
the pairs $(u_j,v_j)$ satisfy the recurrence relation
\begin{equation}\label{lo:pair-recursion}
 (u_{j+1},v_{j+1})=
 \begin{cases}
  (u_j+1,v_j), & u_j<v_j,\\
  (u_j,v_j+1), & u_j=v_j.
 \end{cases}
\end{equation}
By \eqref{lo:gamma-shifts} and $u_j+v_j=p+1+j$, we can write the parameters of the hypergeometric function as
\begin{equation}\label{lo:basis-parameters}
 A=b+\ell+u_j=\tilde{A}-v_j,\quad
 B=a+\ell+u_j=\tilde{B}-v_j,\quad C=c+\ell.
\end{equation}
Define
\begin{equation}\label{Gjjj}
G_j(z)= \frac{\delta^{u_j}z^{C-1}}{\Gamma(C)}
      {}_2F_1(A,B;C;z).
\end{equation}
Since $C-1=p+1+\ell$, \eqref{lo:basis-inclusion} gives
$\frac{G_j(z)}{z^{p+1}}\in\mathcal F_d(a,b;c;z)$.
Hence $G_j(z)\in\mathcal{S}_M$ by Proposition~\ref{up:identification}.

Moreover, ${}_2F_1(A,B;C;0)=1$, so $G_j(z)$ has a zero
of multiplicity $p+1+d-j$ at $z=0$. These multiplicities
are pairwise distinct, which implies that $G_0,\ldots,G_d$
are linearly independent. By Proposition~\ref{up:identification},
$\dim\mathcal{S}_M=d+1$, and hence $G_0,\ldots,G_d$
form a basis of $\mathcal{S}_M$.

To construct the perturbation, we first determine the sign of each $G_j(z)$ and the limit of $\frac{G_{j+1}(z)}{G_j(z)}$ as $z\to1^-$.

\begin{lemma}\label{lo:endpoint}
For each $0\le j\le d$, $G_j(z)$ and $\Gamma(\tilde{A}-u_j)$ have the same sign for all $z$ sufficiently close to $1$ from the left. Moreover, for $0\le j<d$,
\begin{equation}\label{lo:scales}
 \lim_{z\to1^-}\frac{G_{j+1}(z)}{G_j(z)}=0.
\end{equation}
\end{lemma}
\begin{proof}
As $z\to1^-$, we have $\delta=1-z\to0^+$. For $0\le j\le d$, \eqref{lo:basis-parameters} gives
$$
 C-A-B=v_j-u_j,\qquad C-A=\tilde{B}-u_j,\qquad C-B=\tilde{A}-u_j.
$$
If $u_j<v_j$, then $C-A-B=v_j-u_j>0$, so the hypergeometric series converges absolutely at $z=1$. Abel's theorem and Gauss's summation formula~\cite{AbramowitzStegun} give
$$
\lim_{z\to1^-}{}_2F_1(A,B;C;z)
={}_2F_1(A,B;C;1)
=\frac{\Gamma(C)\Gamma(C-A-B)}
       {\Gamma(C-A)\Gamma(C-B)}.
$$
If $u_j=v_j$, then $C=A+B$. By~\cite{AbramowitzStegun} and $\delta=1-z$,
$$
\lim_{z\to1^-}
\frac{{}_2F_1(A,B;C;z)}{\log\!\left(\frac{1}{\delta}\right)}
=\frac{\Gamma(C)}{\Gamma(A)\Gamma(B)}.
$$
Substituting these limits into \eqref{Gjjj} and using $z^{C-1}\to1$, we obtain
$$
 G_j(z)\sim
 \left\{
 \begin{array}{@{}ll@{}}
 \displaystyle\frac{\delta^{u_j}\Gamma(v_j-u_j)}
                    {\Gamma(\tilde{A}-u_j)\Gamma(\tilde{B}-u_j)}, & u_j<v_j,\\[8pt]
 \displaystyle\frac{\delta^{u_j}\log\!\left(\frac{1}{\delta}\right)}
                    {\Gamma(\tilde{A}-u_j)\Gamma(\tilde{B}-u_j)}, & u_j=v_j.
 \end{array}
 \right.
$$
Since $u_j\le v_j$ and $u_j+v_j=p+1+j$, we have $u_j\le\frac{p+1+d}{2}$. From \eqref{lo:gamma-shifts} and $d=n+2r$, we obtain
$$
 \tilde{B}-u_j\ge\tilde{B}-\frac{p+1+d}{2}=1+\frac{p+n}{2}>0.
$$
Thus $\Gamma(\tilde{B}-u_j)>0$. Moreover, $\tilde{A}-u_j\in\frac{1}{2}+\mathbb{Z}$, so $\Gamma(\frac{1}{2})=\sqrt{\pi}$ and the gamma recurrence~\cite{AbramowitzStegun} show that $\Gamma(\tilde{A}-u_j)$ is finite and nonzero. Hence $G_j(z)$ and $\Gamma(\tilde{A}-u_j)$ have the same sign for all $z$ sufficiently close to $1$ from the left.

Fix $0\le j<d$. If $u_j<v_j$, then \eqref{lo:pair-recursion} gives $(u_{j+1},v_{j+1})=(u_j+1,v_j)$. Thus $u_{j+1}<v_{j+1}$ when $v_j-u_j\ge2$, and $u_{j+1}=v_{j+1}$ when $v_j-u_j=1$. Taking the ratio of the corresponding asymptotic formulas gives
$$
 \frac{G_{j+1}(z)}{G_j(z)}
 =\begin{cases}
 O(\delta)\longrightarrow0, & v_j-u_j\ge2,\\[4pt]
 O\!\left(\delta\log\!\left(\frac{1}{\delta}\right)\right)\longrightarrow0, & v_j-u_j=1,
 \end{cases}\qquad z\to1^-.
$$
If $u_j=v_j$, then $(u_{j+1},v_{j+1})=(u_j,u_j+1)$. Using $\Gamma(1)=1$, we obtain
$$
 \frac{G_{j+1}(z)}{G_j(z)}
 \sim\frac{1}{\log\!\left(\frac{1}{\delta}\right)}
 \longrightarrow0,\qquad z\to1^-.
$$

This completes the proof.
\end{proof}

We now construct a function $M(h)\in\mathcal{S}_M$ with exactly $n+2r+m$ simple zeros on $(0,2)$, thereby attaining the upper bound in \eqref{up:bound}. Recall from \eqref{eq:counts} that
$$
 m=\max\left\{0,\left\lfloor\frac{n-p-1}{2}\right\rfloor\right\}.
$$
\begin{proposition}\label{lo:attain}
The upper bound in \eqref{up:bound} is attained by a function $M(h)\in\mathcal{S}_M$ with exactly $n+2r+m$ simple zeros on $(0,2)$.
\end{proposition}
\begin{proof}
Recall that $d=n+2r$. We first show that $G_d(z)$ has exactly $m$ simple zeros on $(0,1)$. Van Vleck~\cite{VanVleck1902} expressed the number of real zeros of the hypergeometric function in terms of the differences of the exponents at the three singular points of the hypergeometric differential equation. Hammond~\cite{Hammond2006} gave the corresponding formula on $(0,1)$ in terms of the parameters of the hypergeometric function. Specifically, for $A,B,C\in\mathbb{R}$ with $C>1$, the number of zeros of
${}_2F_1(A,B;C;z)$ on $(0,1)$ is
\begin{equation}\label{Erho}
 E(\rho)=
 \begin{cases}
  0, & \rho\le 0,\\
  \lfloor\rho\rfloor, & \rho>0,\quad \rho\notin\mathbb{Z},\\
  \rho-1, & \rho\in\mathbb{Z}^{+},
 \end{cases}
 \end{equation}
where
$$
 \rho=\frac{|A-B|-|1-C|-|C-A-B|+1}{2}.
$$
Take $j=d$ in \eqref{Gjjj}. Then $C=p+2>1$, and $\frac{\delta^{u_d}z^{C-1}}{\Gamma(C)}>0$ for $z\in(0,1)$. By \eqref{lo:gamma-shifts} and \eqref{lo:basis-parameters},
$$
 A=p+r+\frac{3}{2}-v_d,\qquad
 B=p+n+r+\frac{3}{2}-v_d.
$$
From $u_d+v_d=p+1+d$, $d=n+2r$ and $u_d\le v_d$, it follows that
$$
 B-A=n,\qquad C-A-B=v_d-u_d\ge0,\qquad B-C=u_d-p-r-\frac{3}{2}.
$$
Hence
$$
 \rho=\frac{(B-A)-(C-1)-(C-A-B)+1}{2}
     =B-C+1=u_d-p-r-\frac{1}{2}.
$$
Since $u_d,p,r\in\mathbb{Z}$, we have $\rho\in\frac{1}{2}+\mathbb{Z}$. By \eqref{Erho}, the number of zeros of $G_d(z)$ on $(0,1)$ is
\begin{equation}\label{765}
 \max\!\left\{0,\left\lfloor u_d-p-r-\frac{1}{2}\right\rfloor\right\}
 =\max\{0,u_d-p-r-1\}.
\end{equation}

If $d\le p+1$, then \eqref{lo:pair-recursion} gives $u_d=d$. In this case $u_d-p-r-1=d-p-r-1\le-r\le0$, so \eqref{765} shows that $G_d(z)$ has no zeros on $(0,1)$. Moreover, since $n\le d\le p+1$, \eqref{eq:counts} yields $m=0$.

If $d>p+1$, the recurrence \eqref{lo:pair-recursion} gives
$$
 u_d=p+1+\left\lfloor\frac{d-p-1}{2}\right\rfloor.
$$
Since $d=n+2r$ and $r\in\mathbb{Z}$, we have $u_d-p-r-1=\left\lfloor\frac{n-p-1}{2}\right\rfloor$. Substituting this into \eqref{765} shows that $G_d(z)$ has exactly $m$ zeros on $(0,1)$.

By~\cite{AbramowitzStegun}, the hypergeometric function ${}_2F_1(A,B;C;z)$ satisfies the second-order homogeneous linear differential equation
$$
 z(1-z){}_2F_1''(A,B;C;z)+\bigl[C-(A+B+1)z\bigr]{}_2F_1'(A,B;C;z)-AB\,{}_2F_1(A,B;C;z)=0.
$$
Since ${}_2F_1(A,B;C;0)=1$, continuity shows that ${}_2F_1(A,B;C;z)$ is not identically zero on $(0,1)$. Moreover, $z(1-z)>0$ on this interval, so each of its points is an ordinary point of the equation. By uniqueness for the initial value problem, a nontrivial solution can have only simple zeros at ordinary points. Thus every zero of ${}_2F_1(A,B;C;z)$ on $(0,1)$ is simple.
By \eqref{Gjjj}, all $m$ zeros of $G_d(z)$ are simple. Taking a point on either side of each zero gives $m$ pairwise disjoint closed intervals on each of which $G_d(z)$ has opposite signs at the endpoints.

We now perturb $G_d(z)$ so as to preserve its sign at each endpoint of these $m$ intervals and produce $d$ additional zeros just to the left of $z=1$. By \eqref{Gjjj} and ${}_2F_1(A,B;C;0)=1$, $G_d(z)$ is positive for all sufficiently small $z>0$. Since $G_d(z)$ has exactly $m$ zeros on $(0,1)$, all simple, its sign changes at each successive zero. Thus $\operatorname{sgn}(G_d(z))=(-1)^m$ as $z\to1^-$.

Under $h=2z$, the energy interval $(2-\eta,2)$ corresponds to $(1-\frac{\eta}{2},1)$ in the variable $z$. By Lemma~\ref{lo:endpoint}, for all sufficiently small $\eta>0$ this interval lies to the right of the $m$ closed intervals, and each $G_j(z)$ is either strictly positive or strictly negative throughout it. First choose the signs of the nonzero real coefficients $c_j$ so that
$$
 \operatorname{sgn}\bigl(c_jG_j(z)\bigr)=(-1)^{m+d-j}, \qquad z\in\left(1-\frac{\eta}{2},1\right),
 \quad 0\le j\le d-1.
$$
Thus $G_d,c_{d-1}G_{d-1},\ldots,c_0G_0$ have alternating signs on this interval. Let $S_d(z)=G_d(z)$ and $S_j(z)=S_{j+1}(z)+c_jG_j(z)$ for $0\le j\le d-1$. Then
$$
 \begin{aligned}
 S_d(z)     &=G_d(z),\\
 S_{d-1}(z) &=G_d(z)+c_{d-1}G_{d-1}(z),\\
 S_{d-2}(z) &=G_d(z)+c_{d-1}G_{d-1}(z)+c_{d-2}G_{d-2}(z) \quad (d\ge2),\\
            &\ \vdots\\
 S_0(z)     &=G_d(z)+\sum_{j=0}^{d-1}c_jG_j(z).
 \end{aligned}
$$
For $\ell>j$, \eqref{lo:scales} implies $\frac{G_\ell(z)}{G_j(z)}\to0$ as $z\to1^-$. Hence
$$
 \lim_{z\to1^-}\frac{S_j(z)}{G_j(z)}=c_j,\qquad 0\le j\le d-1.
$$
Thus, as $z\to1^-$, the sign of $S_j(z)$ is that of $c_jG_j(z)$, namely $(-1)^{m+d-j}$.

Fix $\tilde{z}_0\in(1-\frac{\eta}{2},1)$. Choose $0<\lvert c_{d-1}\rvert\ll1$ so that $S_{d-1}(\tilde{z}_0)$ has the same sign as $G_d(\tilde{z}_0)$, namely, $\operatorname{sgn}(S_{d-1}(\tilde{z}_0))=(-1)^m$. Since $\operatorname{sgn}(S_{d-1}(z))=(-1)^{m+1}$ as $z\to1^-$, we can choose $\tilde{z}_1\in(\tilde{z}_0,1)$ so that
$$
 S_{d-1}(\tilde{z}_0)S_{d-1}(\tilde{z}_1)<0.
$$
If $d\ge2$, keep $c_{d-1}$ fixed and choose $0<\lvert c_{d-2}\rvert\ll\lvert c_{d-1}\rvert\ll1$ so that $S_{d-2}(\tilde{z}_i)$ and $S_{d-1}(\tilde{z}_i)$ have the same sign for $i=0,1$. Since $\operatorname{sgn}(S_{d-2}(z))=(-1)^{m+2}$ as $z\to1^-$, we can choose $\tilde{z}_2\in(\tilde{z}_1,1)$ such that
$$
 S_{d-2}(\tilde{z}_0)S_{d-2}(\tilde{z}_1)<0,\qquad
 S_{d-2}(\tilde{z}_1)S_{d-2}(\tilde{z}_2)<0.
$$

After $d$ steps we obtain points
$$
 1-\frac{\eta}{2}<\tilde{z}_0<\tilde{z}_1<\cdots<\tilde{z}_d<1,
$$
such that
$$
 S_0(\tilde{z}_{i-1})S_0(\tilde{z}_i)<0,\qquad 1\le i\le d.
$$
Thus $S_0(z)$ has at least one sign-changing zero on each interval $(\tilde{z}_{i-1},\tilde{z}_i)$, and hence at least $d$ distinct sign-changing zeros on $(1-\frac{\eta}{2},1)$.

At each step, we can also choose $\lvert c_j\rvert$ small enough that $S_j(z)$ and $S_{j+1}(z)$ have the same sign at each of the finitely many endpoints of the $m$ fixed intervals. Thus $S_0(z)$ has opposite signs at the endpoints of each fixed interval and has at least one zero strictly between them. Since all these intervals lie to the left of $(1-\frac{\eta}{2},1)$, $S_0(z)$ has at least $d+m$ distinct zeros on $(0,1)$.

Since $S_0(z)$ is a linear combination of the basis functions $G_0(z),\ldots,G_d(z)$, there exists $M\in\mathcal{S}_M$ such that $M(2z)=S_0(z)$. The change of variable $h=2z$ preserves multiplicities, so $M(h)$ has at least $d+m$ distinct zeros on $(0,2)$. By \eqref{up:bound}, it has at most $d+m$ zeros there, counted with multiplicity. Thus $M(h)$ attains the upper bound with exactly $n+2r+m$ simple zeros on $(0,2)$.

This completes the proof.
\end{proof}

\begin{proof}[Proof of Theorem~\ref{thm:main}]
Proposition~\ref{lo:attain} shows that the upper bound \eqref{up:bound} is attained, so $Z_{n,p,r}=n+2r+m$. Substituting the value of $m$ from \eqref{eq:counts} proves Theorem~\ref{thm:main}.
\end{proof}

\section{Examples}\label{sec:numerical}
\begingroup
\setlength{\intextsep}{7pt plus 2pt minus 1pt}
\setlength{\textfloatsep}{11pt plus 2pt minus 2pt}
\setlength{\abovedisplayskip}{5pt plus 2pt minus 1pt}\setlength{\belowdisplayskip}{5pt plus 2pt minus 1pt}
\hspace*{\parindent}
For four choices of the parameters in system~\eqref{eq:system}, we combine analysis and symbolic computation to exhibit perturbations that attain the upper bound in Theorem~\ref{thm:main}. We also plot the zeros in each example.

In system~\eqref{eq:system}, each trigonometric polynomial $Q_{n,s}(x)$ has degree at most $n$, and $[s_1,s_2]$ contains $r+1$ odd integers, the smallest of which is $2p+1$. Table~\ref{num:cases} lists the four choices of $(n,p,r)$. In Examples~A--D below, we give the corresponding rational perturbation coefficients explicitly.

\begin{table}[!htbp]\centering
\setlength{\abovecaptionskip}{0pt}\setlength{\belowcaptionskip}{5pt}
\caption{Parameter values for the four examples.}\label{num:cases}
\small\renewcommand{\arraystretch}{1.08}
\begin{tabular*}{.80\linewidth}{@{\hspace{1.3em}\extracolsep{\fill}}ccccc@{\hspace{1.3em}}}\toprule
Example & $n$ & $[s_1,s_2]$ & $p$ & $r$ \\ \midrule
A & 3 & $[1,4]$ & 0 & 1 \\
B & 3 & $[2,6]$ & 1 & 1 \\
C & 3 & $[1,6]$ & 0 & 2 \\
D & 5 & $[2,6]$ & 1 & 1 \\ \bottomrule
\end{tabular*}
\end{table}

For $0\le s\le r$, take the trigonometric polynomials in~\eqref{eq:melnikov} to be
\begin{equation}\label{num:pert}
 Q_{n,2p+2s+1}(x)=\frac{1}{4^s}\sum_{k=0}^{n}c_{s,k}
 \left(\frac{1+\cos x}{2}\right)^k,\qquad c_{s,k}\in\mathbb Q.
\end{equation}
It follows from~\eqref{pre:poly-coefficients} and~\eqref{num:pert} that $a_{s,k}=\frac{c_{s,k}}{4^s}$. Substituting these coefficients into~\eqref{pre:layer-sum} and setting $h=2z$ and $\delta=1-z$, we obtain
\begin{equation}\label{num:layer-sum}
 \begin{aligned}
 M(2z)
 &=\sum_{s=0}^{r}\sum_{k=0}^{n}2^{2p+2s+3}a_{s,k}\,\mathcal J_{s,k}(1-z)\\
 &=\sum_{s=0}^{r}\sum_{k=0}^{n}\frac{2^{2p+2s+3}}{4^s}\,c_{s,k}\,\mathcal J_{s,k}(1-z)
 =2^{2p+3}\sum_{s=0}^{r}\sum_{k=0}^{n}c_{s,k}\,\mathcal J_{s,k}(1-z).
 \end{aligned}
\end{equation}
The relation between the beta and gamma functions and the identity $\Gamma(\frac{1}{2})=\sqrt{\pi}$ give
\begin{equation}\label{num:beta-factor}
 \mathrm B\!\left(\frac{1}{2},p+s+\frac{3}{2}\right)
 =\frac{\Gamma(\frac{1}{2})\Gamma(p+s+\frac{3}{2})}{\Gamma(p+s+2)}
 =\pi\,\frac{(\frac{1}{2})^{(p+s+1)}}{(p+s+1)!}.
\end{equation}
Dividing~\eqref{num:layer-sum} by $2^{2p+3}\pi z^{p+1}$, substituting~\eqref{pre:hyper} for $\mathcal J_{s,k}(1-z)$, and using~\eqref{num:beta-factor}, we find
\begin{equation}\label{num:normalized}
 \begin{aligned}
 \widehat{M}(z)&:=\frac{M(2z)}{2^{2p+3}\pi z^{p+1}}
 =\sum_{s=0}^{r}\sum_{k=0}^{n}c_{s,k}\,
   \frac{\mathcal J_{s,k}(1-z)}{\pi z^{p+1}}\\
 &=\sum_{s=0}^{r}\sum_{k=0}^{n}c_{s,k}
   \frac{(\frac{1}{2})^{(p+s+1)}}{(p+s+1)!}\,z^s\,
   {}_2F_1\!\left(\frac{1}{2}-k,\frac{1}{2};p+s+2;z\right).
 \end{aligned}
\end{equation}
The denominator is positive for $0<h<2$, so $\widehat M(\frac{h}{2})$ and $M(h)$ have the same sign and the same zeros with the same multiplicities on this interval.

In each example, all unlisted coefficients $c_{s,k}$ are zero. After substituting the coefficients into~\eqref{num:normalized}, we use Maple's \texttt{fsolve} command to approximate the zeros of $\widehat M(\frac{h}{2})$. Around each approximate zero we choose a small interval with rational endpoints so that the intervals are pairwise disjoint. We use interval arithmetic to verify that $\widehat M(\frac{h}{2})$ has opposite signs at the two endpoints of each interval. By the intermediate value theorem, each interval contains at least one zero. The sign changes in the power series coefficients give an upper bound on the number of zeros counted with multiplicity. If this bound equals the number of intervals, then each interval contains exactly one simple zero, and these are all the zeros of $M(h)$ on $(0,2)$.\looseness=-1

Expand~\eqref{num:normalized} in powers of $z$ using the defining series of the hypergeometric function, and let $A_i$ denote the coefficient of $z^i$. Because of the factor $z^s$ in front of each hypergeometric function, only the terms with $0\le s\le\min\{r,i\}$ contribute to $A_i$. Taking the coefficient of $z^{i-s}$ in each corresponding hypergeometric series gives
\begin{equation}\label{num:desc-coeff}
\begin{aligned}
&\widehat M(z)=\sum_{i=0}^{\infty}A_i z^i,\qquad |z|<1,\\
&A_i=\sum_{s=0}^{\min(r,i)}\sum_{k=0}^{n}c_{s,k}
 \frac{(\frac{1}{2})^{(p+s+1)}}{(p+s+1)!}
 \frac{(\frac{1}{2}-k)^{(i-s)}(\frac{1}{2})^{(i-s)}}
      {(p+s+2)^{(i-s)}(i-s)!},\qquad i\ge0.
\end{aligned}
\end{equation}
Recall from~\eqref{up:parameters} that $a=\frac{1}{2}-r$, $b=a-n$, $c=p+2$, and $d=n+2r$. By~\eqref{up:series-weights}, \eqref{up:representation}, and~\eqref{num:normalized}, there is a polynomial $P(X)$ of degree at most $d$ such that these same coefficients satisfy
$$
 A_i=w_iP(i),\qquad w_i=\frac{a^{(i)}b^{(i)}}{c^{(i)}\,i!}\ne0.
$$
Thus the first $d+1$ coefficients in~\eqref{num:desc-coeff} give $P(i)=\frac{A_i}{w_i}$ for $0\le i\le d$. Once $P(X)$ is determined by Lagrange interpolation, the signs of $w_i$ and $P(i)$ determine the number of sign changes in the entire sequence $(A_i)_{i\ge0}$. By Descartes' rule of signs for power series~\cite{Yamamuro1995}, the number of zeros of $\widehat M(z)$ on $(0,1)$, counted with multiplicity, is at most the number of these sign changes. If the number of coefficient sign changes equals the number of disjoint intervals on which the endpoint signs differ, then $M(h)$ has exactly one simple zero on each interval, and these account for all its zeros on $(0,2)$.

In each figure, the horizontal axis shows the energy $h$ on a linear scale, and the vertical axis shows $\widehat{M}\!\left(\frac{h}{2}\right)$ on an inverse hyperbolic sine scale. Both quantities are dimensionless. The factor at the top of each vertical axis applies to all its tick labels. Open circles mark the zeros. In Examples~A, C, and~D, the left panel shows the first zero and the right panel shows the remaining zeros. These right panels and the single panel in Example~B use the same horizontal scale and cover the interval $1.99856\le h\le 1.99984$.

\FloatBarrier

\setlength{\intextsep}{9pt plus 2pt minus 2pt}
\setlength{\abovecaptionskip}{5pt}
\subsection*{Example A}
\addcontentsline{toc}{subsection}{Example A}
\hspace*{\parindent}
Let $n=3$ and $[s_1,s_2]=[1,4]$. Then $p=0$, $r=1$, $d=n+2r=5$, and $m=1$. We substitute the rational coefficients in the left half of Table~\ref{num:data-A} into~\eqref{num:normalized} and apply Maple's \texttt{fsolve} command to $\widehat M(\frac{h}{2})=0$. Solving on each interval between consecutive points in the list $1.8,\,\allowbreak 1.9989,\,\allowbreak 1.9991,\,\allowbreak 1.9993,\,\allowbreak 1.9995,\,\allowbreak 1.9997,\,\allowbreak 1.9999$ gives the six approximations
$$
\begin{array}{ccc}
1.878874610135301,&1.998999888323031,&1.999200340430246,\\
1.999399632904234,&1.999600160320753,&1.999799978090998.
\end{array}
$$
For each approximation we take the interval bounded by the two consecutive integer multiples of $10^{-11}$ on either side. The right half of Table~\ref{num:data-A} lists the six intervals and the signs of the function at their endpoints. Since the intervals are pairwise disjoint and the endpoint signs differ in each, $M(h)$ has at least six distinct zeros on $(0,2)$.

\begin{table}[H]\centering
\caption{Nonzero coefficients and isolating intervals for the zeros of $M(h)$ in Example~A.}\label{num:data-A}
\small\setlength{\tabcolsep}{4pt}\renewcommand{\arraystretch}{1.14}
\begin{minipage}[t]{.43\linewidth}\centering\vspace{0pt}
\begin{tabular*}{\linewidth}{@{\hspace{3pt}\extracolsep{\fill}}cr@{\hspace{3pt}}}\toprule
$(s,k)$ & $10^{17}c_{s,k}$ \\ \midrule
$(0,0)$ & $-2696911481$ \\
$(0,1)$ & $-93992827783693078$ \\
$(0,2)$ & $16674685907128098$ \\
$(0,3)$ & $74398127145502303$ \\
$(1,0)$ & $-31315156463120327$ \\
$(1,3)$ & $100000000000000000$ \\
\bottomrule\end{tabular*}
\end{minipage}\hfill
\begin{minipage}[t]{.53\linewidth}\centering\vspace{0pt}
\begin{tabular*}{\linewidth}{@{\hspace{3pt}\extracolsep{\fill}}ccc@{\hspace{3pt}}}\toprule
No. & Isolating interval for $h$ & Signs \\ \midrule
1 & $(1.87887461013,\,1.87887461014)$ & $(-,+)$ \\
2 & $(1.99899988832,\,1.99899988833)$ & $(+,-)$ \\
3 & $(1.99920034043,\,1.99920034044)$ & $(-,+)$ \\
4 & $(1.99939963290,\,1.99939963291)$ & $(+,-)$ \\
5 & $(1.99960016032,\,1.99960016033)$ & $(-,+)$ \\
6 & $(1.99979997809,\,1.99979997810)$ & $(+,-)$ \\
\bottomrule\end{tabular*}
\end{minipage}
\end{table}
\FloatBarrier

To obtain an upper bound, we substitute the coefficients in Table~\ref{num:data-A} into~\eqref{num:desc-coeff} and compute $A_0,\ldots,A_5$. Here $a=-\frac{1}{2}$, $b=-\frac{7}{2}$, and $c=2$. Computing $w_i$ and then $P(i)=\frac{A_i}{w_i}$ gives the interpolation data below.
\begingroup\renewcommand{\arraystretch}{1.38}
$$
\begin{array}{c@{\qquad}r@{\qquad}r@{\qquad}r}\toprule
i & 10^{17}A_i & w_i & 105\cdot10^{17}P(i) \\ \midrule
0 & -1460008713987079 & 1 & -153300914968643295\\
1 & \frac{42043596429581913}{8} & \frac{7}{8} & 630653946443728695\\
2 & -\frac{432635920627801917}{64} & -\frac{35}{192} & 3893723285650217253\\
3 & \frac{3564855753028797697}{1024} & \frac{35}{1024} & 10694567259086393091\\
4 & -\frac{7360918254965692451}{16384} & -\frac{35}{16384} & 22082754764897077353\\
5 & -\frac{6082030674378771021}{131072} & -\frac{49}{393216} & 39098768621006385135\\ \bottomrule
\end{array}
$$
\endgroup
Since $\deg P\le5$, Lagrange interpolation at these six points gives
$$
\begin{aligned}
105\cdot10^{17}P(X)
 &=43150583696X^5-379233934618192X^4\\
 &\quad+178717684249045204X^3+706058176433494576X^2\\
 &\quad-100441808486133294X-153300914968643295.
\end{aligned}
$$
We use Maple's \texttt{realroot} command to isolate all the real roots of this polynomial. Exactly three are positive. They are simple and lie in $(0,1)$, $(503,504)$, and $(8288,8289)$, respectively. Hence $P(i)P(i-1)<0$ precisely for $i=1,504,8289$. Moreover, the identity
$$
 \frac{w_i}{w_{i-1}}
 =\frac{(i-\frac{3}{2})(i-\frac{9}{2})}{i(i+1)},\qquad i\ge1,
$$
shows that $w_i$ and $w_{i-1}$ have opposite signs precisely for $i=2,3,4$. Since the two sets of indices are disjoint, the sequence $A_i=w_iP(i)$ changes sign precisely at $i=1,2,3,4,504,8289$. By Descartes' rule of signs for power series~\cite{Yamamuro1995}, $\widehat M(z)$ has at most six zeros on $(0,1)$, counted with multiplicity. Together with the six disjoint intervals found above, this shows that $M(h)$ has exactly six simple zeros on $(0,2)$. One is at $h\approx1.878875$, and the other five lie in $(1.9989,1.9999)$, corresponding to $m=1$ and $n+2r=5$, respectively (see Fig.~\ref{num:fig-A}).

\begin{figure}[H]\centering
\includegraphics[width=\linewidth]{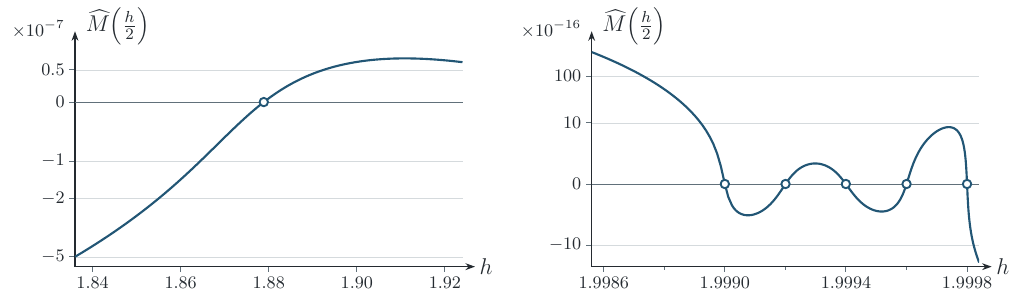}
\caption{The six simple zeros in Example~A. The left panel shows the first zero and the right panel the five zeros near $h=2$.}\label{num:fig-A}
\end{figure}

\newpage

\setlength{\intextsep}{12pt plus 2pt minus 2pt}
\subsection*{Example B}
\addcontentsline{toc}{subsection}{Example B}
\hspace*{\parindent}
Let $n=3$ and $[s_1,s_2]=[2,6]$. Then $p=1$, $r=1$, $n+2r=5$, and $m=0$. Applying the calculation in Example~A to the coefficients in Table~\ref{num:data-B} gives five disjoint intervals with opposite signs at their endpoints. The sequence $(A_i)_{i\ge0}$ changes sign precisely at $i=1,2,3,4,3505$. Thus $M(h)$ has exactly five simple zeros on $(0,2)$, all of which lie in $(1.9989,1.9999)$ (see Fig.~\ref{num:fig-B}).

\begin{table}[H]\centering
\caption{Nonzero coefficients and isolating intervals for the zeros of $M(h)$ in Example~B.}\label{num:data-B}
\small\setlength{\tabcolsep}{4pt}\renewcommand{\arraystretch}{1.20}
\begin{minipage}[t]{.43\linewidth}\centering\vspace{0pt}
\begin{tabular*}{\linewidth}{@{\hspace{3pt}\extracolsep{\fill}}cr@{\hspace{3pt}}}\toprule
$(s,k)$ & $10^{18}c_{s,k}$ \\ \midrule
$(0,0)$ & $3729232724921$ \\
$(0,1)$ & $-1532892262321019030$ \\
$(0,2)$ & $-6720999890630232$ \\
$(0,3)$ & $1519571109534978043$ \\
$(1,0)$ & $-311760699219066065$ \\
$(1,3)$ & $1000000000000000000$ \\
\bottomrule\end{tabular*}
\end{minipage}\hfill
\begin{minipage}[t]{.53\linewidth}\centering\vspace{0pt}
\begin{tabular*}{\linewidth}{@{\hspace{3pt}\extracolsep{\fill}}ccc@{\hspace{3pt}}}\toprule
No. & Isolating interval for $h$ & Signs \\ \midrule
1 & $(1.99899994732,\,1.99899994733)$ & $(-,+)$ \\[4.08pt]
2 & $(1.99920017717,\,1.99920017718)$ & $(+,-)$ \\[4.08pt]
3 & $(1.99939978395,\,1.99939978396)$ & $(-,+)$ \\[4.08pt]
4 & $(1.99960011126,\,1.99960011127)$ & $(+,-)$ \\[4.08pt]
5 & $(1.99979998040,\,1.99979998041)$ & $(-,+)$ \\
\bottomrule\end{tabular*}
\end{minipage}
\end{table}

\begin{figure}[H]\centering
\includegraphics[width=.68\linewidth]{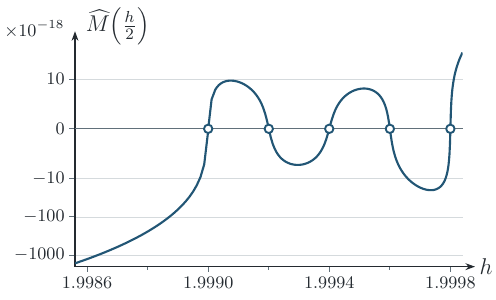}
\caption{The five simple zeros in Example~B.}\label{num:fig-B}
\end{figure}

\newpage

\subsection*{Example C}
\addcontentsline{toc}{subsection}{Example C}
\hspace*{\parindent}
Let $n=3$ and $[s_1,s_2]=[1,6]$. Then $p=0$, $r=2$, $n+2r=7$, and $m=1$. Applying the calculation in Example~A to the coefficients in Table~\ref{num:data-C} gives eight disjoint intervals with opposite signs at their endpoints. The sequence $(A_i)_{i\ge0}$ changes sign precisely at $i=1,2,3,4,5,361,4014,15272$. Thus $M(h)$ has exactly eight simple zeros on $(0,2)$. The first is at $h\approx1.92217$, and the other seven lie in $(1.9985,1.9999)$ (see Fig.~\ref{num:fig-C}).

\begin{table}[H]\centering
\caption{Nonzero coefficients and isolating intervals for the zeros of $M(h)$ in Example~C.}\label{num:data-C}
\small\setlength{\tabcolsep}{4pt}\renewcommand{\arraystretch}{1.20}
\begin{minipage}[t]{.43\linewidth}\centering\vspace{0pt}
\begin{tabular*}{\linewidth}{@{\hspace{3pt}\extracolsep{\fill}}cr@{\hspace{3pt}}}\toprule
$(s,k)$ & $10^{26}c_{s,k}$ \\ \midrule
$(0,0)$ & $921152364601641$ \\
$(0,1)$ & $-192964859920534165637470426$ \\
$(0,2)$ & $220810062469430874209079499$ \\
$(0,3)$ & $-26499111793488364293744338$ \\
$(1,0)$ & $-64321632026633804841938935$ \\
$(1,3)$ & $112256174380456464177487852$ \\
$(2,0)$ & $-31281006220529842923109890$ \\
$(2,3)$ & $100000000000000000000000000$ \\
\bottomrule\end{tabular*}
\end{minipage}\hfill
\begin{minipage}[t]{.53\linewidth}\centering\vspace{0pt}
\begin{tabular*}{\linewidth}{@{\hspace{3pt}\extracolsep{\fill}}ccc@{\hspace{3pt}}}\toprule
No. & Isolating interval for $h$ & Signs \\ \midrule
1 & $(1.92216554561,\,1.92216554562)$ & $(+,-)$ \\
2 & $(1.99859999999,\,1.99860000000)$ & $(-,+)$ \\
3 & $(1.99880000001,\,1.99880000002)$ & $(+,-)$ \\
4 & $(1.99899999997,\,1.99899999998)$ & $(-,+)$ \\
5 & $(1.99920000002,\,1.99920000003)$ & $(+,-)$ \\
6 & $(1.99939999998,\,1.99939999999)$ & $(-,+)$ \\
7 & $(1.99960000000,\,1.99960000001)$ & $(+,-)$ \\
8 & $(1.99979999999,\,1.99980000000)$ & $(-,+)$ \\
\bottomrule\end{tabular*}
\end{minipage}
\end{table}

\begin{figure}[H]\centering
\includegraphics[width=\linewidth]{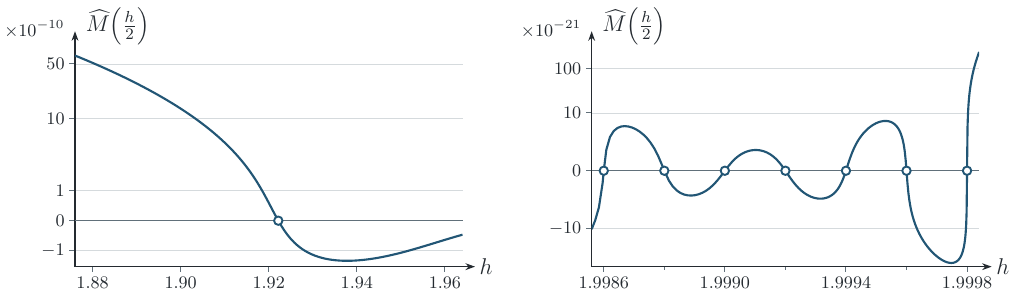}
\caption{The eight simple zeros in Example~C. The left panel shows the first zero and the right panel the seven zeros near $h=2$.}\label{num:fig-C}
\end{figure}

\newpage

\subsection*{Example D}
\addcontentsline{toc}{subsection}{Example D}
\hspace*{\parindent}
Let $n=5$ and $[s_1,s_2]=[2,6]$. Then $p=1$, $r=1$, $n+2r=7$, and $m=1$. Applying the calculation in Example~A to the coefficients in Table~\ref{num:data-D} gives eight disjoint intervals with opposite signs at their endpoints. The sequence $(A_i)_{i\ge0}$ changes sign precisely at $i=1,2,3,4,5,6,1458,9908$. Thus $M(h)$ has exactly eight simple zeros on $(0,2)$. The first is at $h\approx1.33685$, and the other seven lie in $(1.9985,1.9999)$ (see Fig.~\ref{num:fig-D}).

\begin{table}[H]\centering
\caption{Nonzero coefficients and isolating intervals for the zeros of $M(h)$ in Example~D.}\label{num:data-D}
\small\setlength{\tabcolsep}{4pt}\renewcommand{\arraystretch}{1.20}
\begin{minipage}[t]{.43\linewidth}\centering\vspace{0pt}
\begin{tabular*}{\linewidth}{@{\hspace{3pt}\extracolsep{\fill}}cr@{\hspace{3pt}}}\toprule
$(s,k)$ & $10^{27}c_{s,k}$ \\ \midrule
$(0,0)$ & $-310460866660688305$ \\
$(0,1)$ & $-1230458721514041272354556001$ \\
$(0,2)$ & $404470604589865039366313959$ \\
$(0,3)$ & $309965657770810304612583452$ \\
$(0,4)$ & $-580436152383847085279678824$ \\
$(0,5)$ & $1093268370386750836383495961$ \\
$(1,0)$ & $-246090340827848097930858559$ \\
$(1,5)$ & $1000000000000000000000000000$ \\
\bottomrule\end{tabular*}
\end{minipage}\hfill
\begin{minipage}[t]{.53\linewidth}\centering\vspace{0pt}
\begin{tabular*}{\linewidth}{@{\hspace{3pt}\extracolsep{\fill}}ccc@{\hspace{3pt}}}\toprule
No. & Isolating interval for $h$ & Signs \\ \midrule
1 & $(1.33684708410,\,1.33684708411)$ & $(-,+)$ \\
2 & $(1.99859999969,\,1.99859999970)$ & $(+,-)$ \\
3 & $(1.99880000150,\,1.99880000151)$ & $(-,+)$ \\
4 & $(1.99899999702,\,1.99899999703)$ & $(+,-)$ \\
5 & $(1.99920000303,\,1.99920000304)$ & $(-,+)$ \\
6 & $(1.99939999834,\,1.99939999835)$ & $(+,-)$ \\
7 & $(1.99960000044,\,1.99960000045)$ & $(-,+)$ \\
8 & $(1.99979999995,\,1.99979999996)$ & $(+,-)$ \\
\bottomrule\end{tabular*}
\end{minipage}
\end{table}

\begin{figure}[H]\centering
\includegraphics[width=\linewidth]{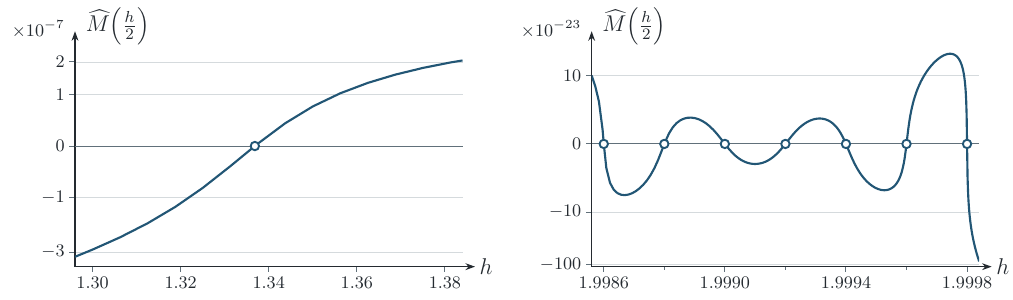}
\caption{The eight simple zeros in Example~D. The left panel shows the first zero and the right panel the seven zeros near $h=2$.}\label{num:fig-D}
\end{figure}
\FloatBarrier
The calculations give exactly $6,5,8,8$ simple zeros of $M(h)$ on $(0,2)$ for Examples~A--D, respectively. For the four parameter choices in Table~\ref{num:cases}, Theorem~\ref{thm:main} gives the respective upper bounds $6,5,8,8$. Thus each of these four perturbations with rational coefficients attains the upper bound for its parameters, in agreement with Theorem~\ref{thm:main}.
\endgroup

\vskip 0.1in \noindent {\bf Acknowledgements}\par\hspace*{\parindent}
The authors are supported by the National Natural Science Foundation of China (No. 12371182), the Hunan Provincial Natural Science Foundation of China (No. 2024JJ4048), and the Science and Technology Innovation Program of Hunan Province (No. 2024RC3002).

\end{document}